\documentclass[11pt,reqno,oneside]{amsart}
\usepackage[letterpaper,textwidth=6.35in,textheight=9.04in,centering,headsep=16pt]{geometry}
\usepackage[T1]{fontenc}
\usepackage{lmodern,amsmath,amssymb,mathtools,graphicx,booktabs}
\usepackage{microtype,xcolor,placeins}
\usepackage{xurl}
\usepackage{caption}
\usepackage[numbers,sort&compress]{natbib}
\definecolor{linkblue}{RGB}{27,67,103}
\usepackage[colorlinks=true,allcolors=linkblue,bookmarksnumbered=true,pdfencoding=auto]{hyperref}
\usepackage[open,openlevel=1]{bookmark}
\usepackage[capitalize,noabbrev]{cleveref}
\hypersetup{pdftitle={Weak instability of the new-7 periodic orbit in the equal-mass planar three-body problem},
 pdfsubject={Reversible shooting and Floquet multipliers for an equal-mass periodic orbit},
 pdfkeywords={Planar three-body problem, periodic orbit, Floquet multipliers, computer-assisted proof}}
\hypersetup{pdfauthor={Minjung Gim}}
\author{Minjung Gim}
\newcommand{\authoraffiliation}{%
  National Institute for Mathematical Sciences,\\
  70 Yuseong-daero 1689beon-gil, Yuseong-gu, Daejeon 34047, Republic of Korea}
\newcommand{\authoremail}{mjgim@nims.re.kr}
\thanks{\href{mailto:\authoremail}{\texttt{\authoremail}}\nopunct}
\makeatletter
\let\article@settitle\@settitle
\renewcommand{\@settitle}{\topskip 19pt\relax\article@settitle}
\renewcommand{\@setauthors}{%
  \vspace{3pt}%
  \begingroup\centering
  {\normalsize\authors\par}%
  \vspace{2pt}%
  {\small\itshape\authoraffiliation\par}%
  \endgroup}
\makeatother
\theoremstyle{plain}
\newtheorem{theorem}{Theorem}[section]

\newtheorem{lemma}[theorem]{Lemma}
\newtheorem{corollary}[theorem]{Corollary}
\theoremstyle{remark}

\numberwithin{equation}{section}
\makeatletter
\renewcommand{\paragraph}{\@startsection{paragraph}{4}%
  \z@{.38\linespacing\@plus.2\linespacing}{-.52em}{\normalfont\bfseries}}
\makeatother
\allowdisplaybreaks[1]
\providecommand{\doi}[1]{\mbox{\href{https://doi.org/#1}{doi:\nolinkurl{#1}}}}
\title[Weak instability of the new-7 orbit]{Weak instability of the new-7 periodic orbit\\ in the equal-mass planar three-body problem}
\date{}

\numberwithin{table}{section}
\DeclareMathOperator{\tr}{tr}
\newcommand{\norm}[1]{\lVert #1\rVert_{\infty}}
\newcommand{\nseven}{\textup{new-7}}
\newcommand{\Fpm}{\mathcal F}
\newcommand{\Bcal}{\mathcal B}
\newcommand{\prgap}{\delta_{\mathrm{pr}}}
\begin{document}

\begin{abstract}
I prove that the planar equal-mass three-body problem at zero angular momentum has a collision-free periodic solution, denoted by new-7, with one elliptic and one real hyperbolic pair of reduced Floquet multipliers. The expanding multiplier exceeds one by about \(2.176\times10^{-13}\). The corresponding pair trace exceeds two by only \(4.735\times10^{-26}\). A computer-assisted proof isolates a zero of three reversible shooting equations, excludes earlier labelled returns and bounds two values of a quadratic polynomial in the pair traces. These estimates also show that as the third mass varies near one, the orbit continues analytically and both pairs retain their type. In a separate numerical experiment, a single Newton step applied to truncated shooting data changes the sign of a projected trace gap. Varying only the observation time also changes this sign.
\end{abstract}
\maketitle

\section{Introduction}\label{sec:intro}

A reciprocal pair of Floquet multipliers can be difficult to classify near \(+1\). If \(s=\lambda+\lambda^{-1}\), then
\[
   s-2=\frac{(\lambda-1)^2}{\lambda}.
\]
For the orbit studied here, a departure of order \(10^{-13}\) in the multiplier therefore requires resolving a gap of order \(10^{-26}\) in the trace. An additional difficulty arises when the computed trajectory nearly closes. The derivative of the flow carries the symmetry directions at the initial state to those at the terminal state. A projection fixed at the initial state may then give a different answer from the reduction at a periodic point.

The name \nseven{} comes from an unpublished numerical search. The rational shooting box in Appendix~\ref{app:centre} specifies the orbit. All bounds and experiments start from explicit data. The proof uses the derivative of the half-period flow twice, first to isolate a periodic point and then to classify its reduced multipliers. The second step avoids solving an ill-conditioned eigenvalue problem near the four trivial multipliers.

For the equal-mass figure-eight, \citet{CM} proved existence by minimizing the action, \citet{KS} gave a computer-assisted stability proof, and \citet{Roberts} used symmetry to recover the nontrivial multipliers from one twelfth of the period. In the spatial problem, \citet{Chen} found very weak instabilities among numerically stable candidates, with growth times of trillions of periods in some cases. For a planar orbit at zero angular momentum we quantify the sensitivity of the projected trace to the closing data and the integration settings.

The half-period search of \citet{HH} and the stability catalogue of \citet{HHT} concern the Eulerian initial configurations used here. Section~\ref{sec:shape} compares the normalized period with the latter catalogue and the shape word with the tables of \citet{LL} and \citet{LJL}.

We also follow the orbit as the third mass varies. A variational equation and an action integral give compatible bounds on the derivative of the normalized period. They exclude a symmetric mass law homogeneous of degree \(5/2\) to first order on this branch.

\section{The orbit and the main result}\label{sec:main}

Let \(r_i\in\mathbb R^2\) be the labelled positions. Set the gravitational constant to one and take \(m_1=m_2=1\) and \(m_3=m>0\). The case \(m=1\) is our main concern. Write \(p=(u_x,u_y,T)\) and \(u=(u_x,u_y)\). The equations and initial data are
\begin{align}
 \ddot r_i&=\sum_{j\ne i}m_j\frac{r_j-r_i}{|r_j-r_i|^3},\qquad i=1,2,3,\notag\\
 (r_1,r_2,r_3)(0)&=\big((-1,0),(1,0),(0,0)\big),\label{eq:euler}\\
 (\dot r_1,\dot r_2,\dot r_3)(0)&=(u,u,-2u/m).\notag
\end{align}
Here \(|\cdot|\) is Euclidean length. The centre of mass is at rest, the angular momentum vanishes and the energy is
\begin{equation}\label{eq:energy}
 E=(1+2/m)|u|^2-\tfrac12-2m,\qquad \mathcal T=T(-E)^{3/2}\quad(E<0).
\end{equation}
Scaling all lengths by a positive factor \(b_0\) multiplies time by \(b_0^{3/2}\) and energy by \(b_0^{-1}\), leaving \(\mathcal T\) unchanged.

\subsection{Shooting coordinates}\label{sec:shoot}
Put \(a=r_1-r_3\), \(b=r_2-r_3\), \(q=(a,b)\) and \(y=(q,\dot q)\). With \(F(x)=x/|x|^3\), the equations for the relative motion are
\begin{equation}\label{eq:relative-newton}
 \begin{aligned}
 \ddot a&=-(1+m)F(a)-F(b)-F(a-b),\\
 \ddot b&=-F(a)-(1+m)F(b)+F(a-b).
 \end{aligned}
\end{equation}
Write \(f_m\) for the first-order vector field and \(\phi_t^m\) for its flow. Define
\begin{align}
 Y(p,m)&=\big((-1,0),(1,0),(1+2/m)u,(1+2/m)u\big),\notag\\
 Z(p,m)&=\phi^m_{T/2}(Y(p,m)),\qquad A(p,m)=D_y\phi^m_{T/2}(Y(p,m)).\label{eq:ZA}
\end{align}
The derivative in \(A\) is taken at fixed time. Set \(c=(a+b)/2\), \(d=(a-b)/2\) and
\begin{equation}\label{eq:shot}
 g(y)=(c_x,c_y,d\cdot\dot d),\qquad H(p,m)=g(Z(p,m)).
\end{equation}
For the finite decimal triple \(\bar p\) of Appendix~\ref{app:centre}, let
\[
 X_\rho=\{p:\norm{p-\bar p}\le\rho\},\qquad X=X_{10^{-72}}.
\]
Write \(\bar p=(\bar u_x,\bar u_y,\bar T)\) and \(\bar u=(\bar u_x,\bar u_y)\). For orientation, the coordinates of \(\bar p\) rounded to five decimal places are \(0.41410\), \(0.28729\) and \(198.81035\).

\begin{theorem}\label{thm:main}
There is a unique zero \(p_*=(u_{x,*},u_{y,*},T_*)\) of \(H(\cdot,1)\) in \(X\). The solution of~\eqref{eq:euler} with these data, denoted by \nseven, is collision-free and has least positive labelled period \(T_*\). Its return map near time \(T_*\), on a transverse section at fixed energy and angular momentum modulo rotations, has a nonreal conjugate pair on the unit circle and a positive reciprocal pair \(\lambda_+,\lambda_+^{-1}\) satisfying
\[
  2.175907144168995<10^{13}(\lambda_+-1)<2.175907144168999 .
\]
In particular, the orbit is linearly unstable.
\end{theorem}

\begin{figure}[tb]
\centering
\includegraphics[width=\linewidth]{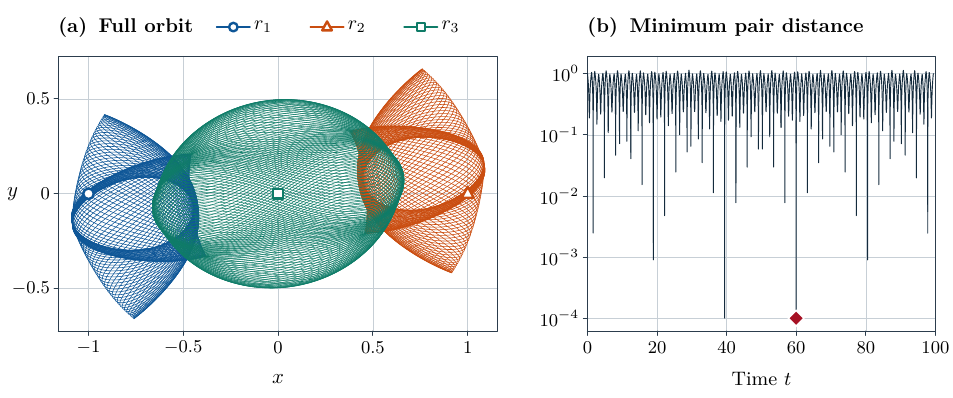}
\caption{The three paths in the centre-of-mass frame over one labelled period (left) and the least pair distance at the half-period mesh points (right). The diamond marks the time used for the upper bound on the minimum distance in Appendix~\ref{app:geometry}.}
\label{fig:orbit}
\end{figure}

\section{Proof of Theorem~\ref{thm:main}}\label{sec:proof}

\subsection{Reversibility and the full return}\label{sec:reversal}
The linear involution
\[
 R(a,b,\dot a,\dot b)=(-b,-a,\dot b,\dot a)
\]
exchanges the outer bodies, rotates by a half-turn and reverses time. Thus \(\phi^m_t R=R\phi^m_{-t}\).

\newpage
\begin{lemma}\label{lem:reversal}
If the half-period solution exists without collision and \(H(p,m)=0\), then it extends to a collision-free \(T\)-periodic solution. Its fixed-time derivative over a period is
\begin{equation}\label{eq:monodromy}
     M=R A^{-1}R A .
\end{equation}
\end{lemma}
\begin{proof}
The angular momentum about the centre of mass is
\(2d\times\dot d+[2m/(m+2)]c\times\dot c\), where \(x\times y=x_1y_2-x_2y_1\).
At half-time \(c=0\), so conservation gives \(d\times\dot d=0\). As \(d\ne0\) and \(d\cdot\dot d=0\), we have \(\dot d=0\). Thus both endpoints lie in \(\operatorname{Fix}R=\{c=0,\ \dot d=0\}\). Reversing the first half gives the second half and its derivative \(RA^{-1}R\), proving~\eqref{eq:monodromy}.
\end{proof}

\subsection{Isolation of the shooting root}\label{sec:contraction}
We give the argument for \(p\in X_\rho\) and \(|m-1|\le\mu\), so that the same computation applies in Section~\ref{sec:mass}. Appendix~\ref{app:methods} encloses the flow throughout each half-period, including the time variation, and bounds
\begin{equation}\label{eq:DH}
 H_p=Dg(Z)\big[A\,Y_{u_x},\ A\,Y_{u_y},\ f_m(Z)/2\big].
\end{equation}
Subscripts on \(H,Y\) denote partial derivatives. Let \(C\) be the exact inverse of the midpoint of the interval matrix enclosing \(H_p\). For row \(i\) define
\begin{align}
 q_i&=\sup_{p,m}\sum_j |(I-CH_p)_{ij}|,\qquad \theta=\max_i q_i,\notag\\
 \eta&=\max_i\left(q_i+
 \frac{|(CH(\bar p,1))_i|+\mu\sup_{p,m}|(CH_m)_i|}{\rho}\right).
 \label{eq:eta}
\end{align}
The suprema are over the indicated box. For each \(m\), the map \(p\mapsto p-CH(p,m)\) has Lipschitz constant at most \(\theta\). By first varying the mass at the centre and then varying \(p\), its image lies within \(\eta\rho\) of \(\bar p\) in the maximum norm. The first row of Table~\ref{tab:proof} gives \(\theta,\eta<1\) for \(X\) at \(m=1\). The contraction theorem and Lemma~\ref{lem:reversal} give existence and uniqueness in the box and a periodic solution. The last row also gives uniqueness in the larger box \(X_{2\times10^{-40}}\).

\subsection{Reduction and the trace test}\label{sec:trace}
The relative kinetic energy is \(\dot q^{\mathsf T}G_m\dot q/2\), where
\[
 G_m=\frac{1}{m+2}
 \begin{pmatrix}m+1&-1\\-1&m+1\end{pmatrix}\otimes I_2,\qquad
 \Omega_m=\begin{pmatrix}0&G_m\\-G_m&0\end{pmatrix}.
\]
The matrix \(M\) preserves \(\Omega_m\). Let \(V\) be the span of the flow and rotation tangents at the periodic point. Their position components are two identical nonzero velocities and two opposite unit vectors, respectively, so \(\dim V=2\). Energy and angular momentum commute, hence \(V\) is isotropic. The joint energy and angular-momentum tangent space is \(V^{\Omega_m}\). Corrections to the return time and rotation lie in \(V\), so the reduced derivative is the map induced on \(V^{\Omega_m}/V\).

At the return, \(M\) fixes both tangents. By symplectic duality it acts trivially on \(\mathbb R^8/V^{\Omega_m}\) as well. The middle quotient is four-dimensional and symplectic. Its reciprocal characteristic polynomial gives
\begin{equation}\label{eq:chi}
 \det(zI-M)=(z-1)^4(z^2-s_1z+1)(z^2-s_2z+1).
\end{equation}
The pair traces \(s_1,s_2\) need not be real a priori. Write \(\tau=\tr M-4\) and \(P(x)=(x-s_1)(x-s_2)\). Since
\(\tau=s_1+s_2\) and \(\tr(M^2)=s_1^2+s_2^2\), we have
\begin{equation}\label{eq:trace}
 2P(x)=(\tau-x)^2+x^2-\tr(M^2).
\end{equation}
The two strict signs in Table~\ref{tab:spectral} give \(P(-2)>0>P(2)\). The monic real quadratic \(P\) has one root \(s_2\in(-2,2)\) and one root \(s_1>2\). Substitution into~\eqref{eq:chi} gives the asserted multiplier types. Appendix~\ref{app:sign} derives the enclosure of \(\lambda_+\).

\subsection{Least period and orbital instability}\label{sec:period}
On \(0\le t\le 1/16\) the velocity \(\dot a_x\) is positive. On every remaining interval through \(T_*/2\), at least one component of the state is separated from its initial value. The continuous bounds are given in Appendix~\ref{app:geometry}. If \(0<t<T_*\) were a period, then \(T_*-t\) would be a period as well, putting a return in \((0,T_*/2]\). The centre of mass is fixed, so the same exclusion holds for labelled inertial states. This completes the proof of Theorem~\ref{thm:main}.

\begin{corollary}\label{cor:nonlinear}
At fixed energy and angular momentum, \nseven{} is Lyapunov unstable modulo planar rotations.
\end{corollary}
\begin{proof}
The rotation action is free on labelled collision-free states. In local section coordinates \((x,\zeta)\) the derivative of the reduced return is \(\operatorname{diag}(\lambda_+,D_0)\), where \(x\) is the expanding coordinate. The other three eigenvalues are distinct. On the complementary invariant subspace one can choose a norm with \(\|D_0\|\le1\). Let \(\alpha=(\lambda_+-1)/4\). In a sufficiently small ball the nonlinear remainder is bounded by \(\alpha\max(|x|,\|\zeta\|)\). In the cone \(\|\zeta\|\le|x|\) the next iterate satisfies
\[
 |x'|\ge(\lambda_+-\alpha)|x|,\qquad
 \|\zeta'\|\le(1+\alpha)|x|\le|x'|.
\]
Choose a smaller ball whose image stays in the section chart. Points arbitrarily close to the origin with \(x\ne0\) in the cone leave that ball after finitely many iterates. The first exit is in a compact annulus disjoint from the reduced orbit. This also applies if the return is an iterate of the first return.
\end{proof}

\subsection{Identifying the orbit}\label{sec:shape}
Identify the plane with \(\mathbb C\) and write the shape coordinate \(w=(r_3-r_1)/(r_2-r_1)=a/(a-b)\). Binary collisions correspond to \(0,1,\infty\) on the shape sphere \citep{Montgomery,SD}. Record downward crossings of \((1,\infty)\) and \((-\infty,0)\) by \(\mathsf a\) and \(\mathsf b\), respectively, and upward crossings by their inverses. Appendix~\ref{app:geometry} relates the exact orbit to the polygon used for the crossing count.

The cyclically reduced word has length 184 and no proper divisor gives a repeating block. Both cyclic relabellings give length 218. A choreography with successive time shifts \(T_*/3\) would preserve the conjugacy class under a cyclic relabelling, so \nseven{} is not such a choreography. No full or primitive word matched the 695 records of \citet{LL} or the 1,349 records of \citet{LJL} after allowing permutations of the labels, reflection, time reversal and changes of base point.

After relabelling, \citet{HHT} use the same section and list 971 initial conditions for 685 stable orbits. The closest entry to \(\mathcal T_*=T_*(-E_*)^{3/2}\simeq455.5074\) is \(452.5880\) (rows 275 and 276), where \(E_*\) is the energy of \nseven. As the largest entry is below \(800<2\mathcal T_*\), no listed period is a positive integer multiple of \(\mathcal T_*\).

\clearpage
\section{Numerical experiments}\label{sec:experiments}
\suppressfloats[t]

\subsection{A projected trace at an approximate return}\label{sec:projection}
We use point arithmetic to test how the projected trace gap depends on the input data and the integration method. The proof in Section~\ref{sec:proof} uses the interval enclosure at the exact root.

Let \(z\) denote the initial state in the twelve inertial coordinates, and let \(\Phi_t\) be the equal-mass flow in those coordinates. At \(z\) take the seven directions of translation, uniform velocity change, rotation, time translation and Newtonian scaling. Let \(Q\) have orthonormal columns spanning their Euclidean orthogonal complement. Keeping \(Q\) fixed, put
\begin{equation}\label{eq:project}
 D(t)=Q^{\mathsf T}D_z\Phi_t(z)Q,\qquad
 U(t)=\tr D(t)-1,\quad V(t)=\tr(D(t)^2)-1 .
\end{equation}
At an exact return the seven directions span an invariant space with all multipliers equal to one. Indeed, a uniform velocity change acquires a translation and the scaling direction acquires a multiple of the flow direction. The remaining five-dimensional quotient retains one unit multiplier and the two nontrivial pairs. Hence at that return \(U=s_1+s_2\) and \(V=s_1^2+s_2^2-4\). For real \(s_1,s_2\) the larger trace minus two is
\begin{equation}\label{eq:gap}
 \prgap(t)=\frac{U(t)+\sqrt{2V(t)-U(t)^2+8}}{2}-2 .
\end{equation}
At an approximate return \(D_z\Phi_t(z)\) takes the initial flow direction to the terminal one, which can lie outside the initial seven-dimensional space. Equation~\eqref{eq:gap} then defines a diagnostic whose sign need not classify the nearby periodic orbit \citep[see also][]{FJ}.

\paragraph{Input and time controls.}
We integrate the relative state and its eight variational columns over the entire nominal period. The inertial derivative follows by adding the free centre-of-mass motion. Write \(\mathcal D=\|\phi^1_T(Y(p,1))-Y(p,1)\|_2\) for the return defect. Truncating the three components of \(\bar p\) towards zero at 24 significant digits gives \(p_0\). The first two rows of Table~\ref{tab:projection-control} compare \(p_0\) with the result of one numerical Newton step,
\[
  \widehat p_1=p_0-\widehat H_p(p_0,1)^{-1}\widehat H(p_0,1),
\]
where hats indicate quantities computed by point arithmetic. The truncation was chosen after examining rounding and time sensitivity. Both runs use the same integration settings. The sign changes and \(\mathcal D\) falls by more than fourteen orders of magnitude. The distance \(\norm{\widehat p_1-\bar p}\) is about \(7.15\times10^{-37}\), well outside \(X\). Neither input is used as an exact periodic point.

\begin{table}[tb]
\centering\small
\caption{Point calculations of the return defect and projected trace gap. Rows 1--7 use \nseven{} data. In the last four rows the digits refer to nearest rounding of all three inputs of catalogue row 906, with ties to even. Here \(b_f\) counts fractional bits and \(\alpha\) is the step factor.}
\label{tab:projection-control}
\begin{tabular}{@{}lcrrr@{}}
\toprule
Input & \(b_f\) & \(\alpha\) & \(\mathcal D\) & \(\prgap(T)\)\\
\midrule
\(p_0\), truncated & 192 & 0.65 & \(8.56\times10^{-22}\) & \(-1.45\times10^{-20}\)\\
\(\widehat p_1\), one Newton step & 192 & 0.65 & \(1.54\times10^{-36}\) & \(+4.73\times10^{-26}\)\\
\(\bar p\) & 192 & 0.65 & \(9.66\times10^{-36}\) & \(+4.73\times10^{-26}\)\\
\(\bar T-2\times10^{-28}\), fixed \(\bar u\) & 192 & 0.65 & \(5.55\times10^{-28}\) & \(-8.08\times10^{-27}\)\\
\(\bar T+2\times10^{-28}\), fixed \(\bar u\) & 192 & 0.65 & \(5.55\times10^{-28}\) & \(+1.03\times10^{-25}\)\\
\(\bar p\) & 192 & 0.90 & \(1.11\times10^{-29}\) & \(-5.59\times10^{-23}\)\\
\(\bar p\) & 384 & 0.90 & \(1.43\times10^{-53}\) & \(+4.73\times10^{-26}\)\\
\addlinespace
906, published & 256 & 0.90 & \(7.89\times10^{-46}\) & \(-4.80\times10^{-26}\)\\
906, 40 digits & 256 & 0.90 & \(6.40\times10^{-37}\) & \(-4.80\times10^{-26}\)\\
906, 30 digits & 256 & 0.90 & \(8.05\times10^{-27}\) & \(+2.01\times10^{-23}\)\\
906, 24 digits & 256 & 0.90 & \(1.01\times10^{-20}\) & \(+2.47\times10^{-17}\)\\
\bottomrule
\end{tabular}
\end{table}

A time shift alone suffices to change the sign. For a positive radicand, differentiating~\eqref{eq:gap} at fixed initial state gives
\[
 \prgap'(t)=\frac12\left(U'(t)+
 \frac{V'(t)-U(t)U'(t)}{\sqrt{2V(t)-U(t)^2+8}}\right),
 \qquad V'=2\tr(DD').
\]
At \(\bar p\) the run with 384 fractional bits gives \(\prgap'(\bar T)\simeq276.86145\). The resulting first-order estimate for the time shift to a zero is \(-1.71\times10^{-28}\). This estimate motivated the two time shifts in Table~\ref{tab:projection-control}. Likewise, truncation and nearest rounding to 24 digits give the same velocities here, but the rounded period is longer by \(10^{-21}\). The latter choice gives a positive gap of \(2.62\times10^{-19}\).

\paragraph{Step selection.}
For \(b_f=192,256,384\) the fixed-point Taylor integrator uses degree and threshold \((N,\varepsilon_{\rm step})\) equal to \((52,10^{-37})\), \((65,10^{-48})\) and \((84,10^{-60})\), respectively. The trial step is the smaller of the remaining time and
\(0.24\min_{i<j}\bigl[r_{ij}/\max(v_{ij},\sqrt{2/r_{ij}})\bigr]\), where \(r_{ij}\) and \(v_{ij}\) are pair distances and relative speeds. In time scaled to that trial step let \(c_k\) be the largest absolute position coefficient of degree \(k\). The accepted fraction is
\[
 \min\left\{1,\ \alpha
 \min_{\substack{N-2\le k\le N\\c_k>0}}(\varepsilon_{\rm step}/c_k)^{1/k}\right\},
\]
with an empty inner minimum interpreted as \(+\infty\). This criterion uses position coefficients only. At 192 fractional bits, changing \(\alpha\) alone from 0.65 to 0.90 reverses the sign at \(\bar p\). Thus even a small return defect gives no assurance that this calculation resolves the trace gap.

\paragraph{A comparison from the stability catalogue.}
In the table of \citet{HHT} the absolute larger-trace gaps of rows 906 and 907 are closest to the value for \nseven{} on a logarithmic scale. We chose the lower row number to break the tie. Its published stability angle gives a gap near \(-4.80\times10^{-26}\). At 30 digits the computed gap becomes positive despite \(\mathcal D<10^{-26}\). In the same rounding test the figure-eight (row 1), with a gap near \(-2.80\times10^{-3}\), retains its negative sign at every precision.

\subsection{Separation after one period}\label{sec:growth}
Let \(e\) be a Euclidean unit eigenvector of a numerical approximation to \(M\) in~\eqref{eq:monodromy}, for either of its two real nontrivial multipliers. Integrate the two initial states \(Y(\bar p,1)\pm\varepsilon e\) separately for time \(\bar T\), with no correction of the energy or angular momentum. Denote their final states by \(y_\pm\) and put
\[
 \gamma(\varepsilon)=\frac{\|y_+-y_-\|_2}{2\varepsilon}-1.
\]
For exact data and an exact eigenvector, differentiability gives \(\gamma(\varepsilon)\to|\lambda|-1\) as \(\varepsilon\downarrow0\).

\begin{table}[htbp]
\centering\small
\caption{Relative change in separation after one period. Both settings (degree 78 with 320 fractional bits and degree 68 with 384 fractional bits) agree to the digits shown.}
\label{tab:finite-growth}
\begin{tabular}{@{}lcr@{}}
\toprule
Direction & \(\varepsilon\) & \(10^{13}\gamma(\varepsilon)\)\\
\midrule
Expanding & \(10^{-16}\) & \(+2.1759071441690\)\\
Expanding & \(10^{-25}\) & \(+2.1759071441690\)\\
Contracting & \(10^{-25}\) & \(-2.1759071441685\)\\
\bottomrule
\end{tabular}
\end{table}

Both calculations used the same initial directions, computed from a degree-91 half-period integration with 384 fractional bits. Repeating the eigendirection calculation at degree 124 with 448 fractional bits changed each unit vector by less than \(3\times10^{-27}\) up to sign. The values in Table~\ref{tab:finite-growth} are numerical estimates. The much longer time \(1/\log\lambda_+\simeq4.60\times10^{12}\) periods is the linearized e-folding time in the expanding direction.

\section{Variation of the third mass}\label{sec:mass}

\begin{corollary}\label{cor:mass}
For every \(m\) in \(I_m=[1-10^{-68},1+10^{-68}]\) there is exactly one zero \(p(m)\) of \(H(\cdot,m)\) in \(X_{10^{-65}}\). These points form a real-analytic branch through \(p_*\). The corresponding orbits are collision-free, have least labelled period \(T(m)\), and have the same reduced multiplier types and shape-word conjugacy class as \nseven.
\end{corollary}
\begin{proof}
The uniform bounds in Tables~\ref{tab:proof} and~\ref{tab:massbranch} give the contraction of Section~\ref{sec:contraction} and both strict trace signs. In particular \(H_p\) is invertible. Analyticity away from collisions and the implicit function theorem give a local branch at each mass, including extensions past the endpoints. Uniqueness makes these branches agree where they overlap. At \(m=1\) the smaller box \(X\) lies in the branch box. The estimates of Appendix~\ref{app:geometry} apply throughout the latter. Rescaling each orbit to the time interval \([0,1]\) now gives a homotopy through collision-free closed paths.
\end{proof}

The width of \(I_m\) reflects the precision needed for the trace test and gives only a lower bound on the range of persistence. Determining the first change in multiplier type along this branch remains open.

\subsection{An action formula for the normalized period}
For any differentiable collision-free periodic branch with these masses,
\begin{equation}\label{eq:massaction}
 \mathcal T'(m)=\frac{\sqrt{-E}}2\int_0^{T(m)}
 \left(\frac{|\dot r_3|^2}{2}+\frac1{|a|}+\frac1{|b|}\right)\,dt .
\end{equation}
To see this, let \(\pi_i=m_i\dot r_i\) and denote the Hamiltonian by \(\mathcal H\). The virial identity yields
\[
 J=\oint\sum_i\pi_i\cdot dr_i=2\int_0^T K\,dt=-2ET,
\]
where \(K\) is kinetic energy. In particular \(E<0\). Parametrize each closed orbit by \(t/T(m)\), differentiate \(J\) and integrate by parts around the loop. Hamilton's equations give
\[
 J'=TE'-\int_0^T\partial_m\mathcal H\,dt,\qquad
 \partial_m\mathcal H=-\frac{|\pi_3|^2}{2m^2}-\frac1{|a|}-\frac1{|b|}.
\]
The partial derivative holds the canonical variables fixed \citep[cf.\ Eq.~(27)]{Semay}. Equating the two expressions for \(J'\) and using~\eqref{eq:energy} proves~\eqref{eq:massaction}. Thus \(\mathcal T\) increases with \(m\).

\subsection{A local test of mass scaling}
Write \(W(m)=\mathcal T(m)/184\), the normalized period per letter. Appendix~\ref{app:mass} gives two evaluations of \(W'(1)\), by shooting and by the action integral. Both give \(W'(1)\simeq2.69413001287\). The slope \(3.074\) of \citet{LJL} is a fit across families and masses.

For comparison with mass-scaling laws \citep{Sun,Sun26}, suppose \(W(m)=k\Psi(1,1,m)\) holds to first order at \(m=1\), where \(k\) is fixed on this branch and \(\Psi\) is differentiable, symmetric and homogeneous of degree \(5/2\). The three partial derivatives of \(\Psi\) agree at equal masses. Euler's identity then forces \(W'(1)=5W(1)/6\simeq2.063\), excluded by Table~\ref{tab:massslope}. This tests the stated first-order identity on this branch only.

\clearpage
\FloatBarrier
\appendix
\numberwithin{figure}{section}
\section{Exact centre of the shooting cube}\label{app:centre}
These finite decimals specify the centre \(\bar p\) of the closed cube \(X\) in Theorem~\ref{thm:main}. For each coordinate, read its blocks from top to bottom as one decimal. The radius \(10^{-72}\) applies in each coordinate.
\begin{center}
\begin{tabular}{@{}ll@{}}\toprule
Coordinate & Decimal blocks\\\midrule
$\bar u_x$ & \texttt{0.414103350157899726010841457377373109}\\
 & \texttt{75538615361984459635616203148759016565}\\
 & \texttt{2616962064643333704677348508226173585}\\
\addlinespace
$\bar u_y$ & \texttt{0.287288355696207986921568386064942901}\\
 & \texttt{56556660559593054496946845723860838082}\\
 & \texttt{608520384142330692533626509748286816}\\
\addlinespace
$\bar T$ & \texttt{198.8103504110285038084356638270736642}\\
 & \texttt{55472917261939394964329548181627844284}\\
 & \texttt{227889059283716788578517568912786464}\\
\bottomrule\end{tabular}
\end{center}

\section{Validation of the half-period flow}\label{app:methods}

This appendix gives the estimates behind the numerical part of the proof. Supplement~S1 contains the dyadic mesh, the programs that verify it and the coefficient-level rounding estimates. Throughout, \(\norm{\cdot}\) is the maximum norm or its induced matrix norm. We use \(d_{\min}=\min_{0\le t\le T}\min_{i<j}|r_i(t)-r_j(t)|\) for the least Euclidean separation over one period.

\subsection{Reference mesh and continuous bounds}\label{app:geometry}
Put \(\epsilon=2^{-512}\). The verifier uses \(12{,}192\) intervals of lengths \(\ell_j\) and dyadic reference states \(y_j\). Their times run from zero to \(t_f=\epsilon\lfloor\bar T/(2\epsilon)\rfloor\). The initial velocities are \(3\epsilon\lfloor\bar u_i/\epsilon\rfloor\) for each relative body and component \(i=x,y\). On one interval suppress \(j\), use the unit time variable \(s=(t-t_j)/\ell\), and work in \((q,\ell\dot q,m)\) with \(m'=0\). The reference mass is one.

For each pair let \(x,v\) be its displacement and velocity at the left reference knot. Choose \(d_0\) by rounding \(0.84\) times the least left distance down on the dyadic grid, rounding each distance down first. Where all distances exceed \(d_0\), every pair acceleration has Euclidean length at most \(5/d_0^2\) for the masses considered. The lower bound tested on each step is
\begin{equation}\label{eq:clearance}
 d_{\rm arc}=\min_{\rm pairs}\min_{0\le t\le\ell}|x+tv|
              -\frac{5\ell^2}{2d_0^2}-2^{-35}>d_0>5\times10^{-5}.
\end{equation}
The inner minimum uses the perpendicular projection on a segment and an integer square root. The incoming physical error is below \(2^{-91}\) per coordinate by Section~\ref{app:frame}. Thus the reserve \(2^{-35}\) covers the initial errors, and a first exit at \(d_0\) would contradict~\eqref{eq:clearance}. The same comparison applies to the polynomial of Section~\ref{app:local}. At mass one its pair acceleration has force weight at most four, leaving room within the factor five for the defect. Both paths stay in the same ball about the straight path at each instant, as do the segments between them.

Over the first two steps, ending at \(t=1/16\), subtracting \(5\ell/d_0^2+2^{-35}\) from the left value of \(\dot a_x\) gives a lower bound above \(0.9423\). On each later step we test the eight components separately. For a position component the change from its left reference value is at most
\(\ell|v_i|+5\ell^2/(2d_0^2)+2^{-35}\), and for a velocity component it is at most \(5\ell/d_0^2+2^{-35}\). At least one component stays more than \(0.001117\) from its initial interval. The reserve also covers the terminal time correction below. Reversal extends the lower distance bound to the full period. For the upper bound we use \(|b|\) at the single knot \(t=59.9666125774383544921875\), adding \(2^{-90}\) for the error in the two coordinates.

\paragraph{The shape word.}
For every pair the verified displacement over one step, including endpoint errors, is less than \(|x|/5\). At the last vertex we project onto \(a=-b\) and round dyadically, with the shift included in the reserve. Extend these reference vertices by \(R\) in reverse order. Both \(w\) and \(w-1\) in Section~\ref{sec:shape} are ratios of pair displacements. Each ratio changes by at most \((1/5+1/5)/(1-1/5)=1/2\) relative to its initial value. Thus the shape arc and the chord of its reference vertices lie in the intersection of two convex disks avoiding \(0\) and \(1\). Straight-line interpolation gives a homotopy to the polygon. For the last arc its parameter is rescaled to end at the true half-time. Each cut intersection is decided by integer cross multiplication, assigning real vertices to the upper half-plane by an arbitrarily small common upward perturbation. The argument also applies after permuting the labels.

\subsection{Polynomial residuals}\label{app:local}
The position polynomial has degree 124 and the nine variation polynomials have degree 108. Eight columns vary the scaled initial state and one varies the mass at fixed initial state. Scaled velocities are the derivatives of these position polynomials. Local arithmetic uses signed integers with 128 integer bits and 512 fractional bits. Each fixed-point multiplication or division by a positive integer incurs an absolute error below \(\epsilon\). Floating-point estimates propose steps and reciprocal seeds. The verifier checks the proposed dyadic data and the final reciprocal residuals.

For each pair displacement polynomial \(\mathcal X\) put \(S={\mathcal X}\cdot {\mathcal X}\) and take \(r\) to be the largest power of two at most \(\norm{{\mathcal X}(0)}\). Let \(r_0\) be the least of the three values of \(r\) on the step. To approximate \(S^{-\nu/2}\) for \(\nu=3,5\), form degree-122 polynomials \(V_\nu\) using the rounded version of
\[
 2n S_0(V_\nu)_n=-\sum_{i=1}^n(2n+(\nu-2)i)S_i(V_\nu)_{n-i}.
\]
Write
\(\|v\|_8=\sum_k |v_k|8^k\) for the weighted coefficient norm of a scalar polynomial \(v(s)=\sum_k v_k s^k\). For vector polynomials take the maximum over components. The verifier bounds the coefficients by integer powers of two and tests
\begin{align*}
 &2^{-36}\le\ell<1,\quad 2^{-14}\le r\le2,\quad \ell^2/r^3\le1,\quad
   \|{\mathcal X}\|_8\le 8r,\\
 &\sum_{k\ge1}|{\mathcal X}_{i,k}|\le r/2,\qquad
   \|V_3\|_8\le64r^{-3},\qquad \|V_5\|_8\le1024r^{-5}.
\end{align*}
In particular \(r/2\le|{\mathcal X}(s)|\le4r\) on the unit interval.

\paragraph{Inverse powers.}
Set \(\xi=S/r^2\), \(v_\nu=r^\nu V_\nu\) and \(L_\nu=2\xi v_\nu'+\nu\xi'v_\nu\). The coefficients of \(L_\nu\) through degree 121 contain the rounding errors of the recurrence. Their absolute sum is below \(2^{-390}\). For example, each coefficient of the computed square sum differs from that of \(S\) by less than \(2^8\epsilon\). The recurrence numerator is below \(2^{68}\) in absolute value, and the tested reciprocal has relative residual below \(2^{-479}\). Including the truncated products and replacing the computed square coefficients by the exact ones costs less than
\(2^{68-479}+2^{19}\epsilon+2^{108}\epsilon\) per coefficient before normalization. Summing and using \(r^{\nu-2}\le8\) gives the stated bound. The initial residual \(|\xi(0)^{\nu/2}v_\nu(0)-1|\) is below \(2^{-410}\).

Since \(\|\xi\|_8\le128\), the remaining terms of \(L_\nu\) on the unit interval are bounded by
\[
  8^{-123}(2\cdot122+248\nu)\,128\,\|v_\nu\|_8 .
\]
Integrating \((\xi^{\nu/2}v_\nu)'=\xi^{\nu/2-1}L_\nu/2\) with \(1/4\le\xi\le16\) yields
\[
 |V_3-S^{-3/2}|<2^{-340}r^{-3},\qquad
 |V_5-S^{-5/2}|<2^{-328}r^{-5}.
\]

\paragraph{State and variations.}
The tail of \({\mathcal X}V_3\) starting at degree 123 is bounded by \(8^{-123}\cdot8\cdot64/r^2\). Together with the inverse-power error and the retained coefficient errors this gives a scaled acceleration defect below \(2^{-334}\ell^2/r_0^2+2^{-425}\). For the variation of a pair, the polynomial force derivative uses \(V_3 I-3V_5{\mathcal X}{\mathcal X}^{\mathsf T}\), with the second diagonal entry computed from the trace \(-V_3\). Each entry has weighted norm below \(2^{19}/r^3\). Each pair variation has weighted norm at most 64. The product tail beyond degree 106 is thus bounded per row by \(8^{-107}2^{26}/r^3\). Including the inverse-power errors, the mass source \((-F(a),-F(b))\) in the acceleration and rounding gives a scaled variational defect below \(2^{-287}\) per column.

On the tube in~\eqref{eq:clearance} the scaled augmented field has first derivative norm at most one and second derivative norm at most
\begin{equation}\label{eq:hessian}
 K_2=400\ell^2/d_0^4+12\ell^2/d_0^3 .
\end{equation}
Indeed \(\norm{DF(x)}\le6/|x|^3\) and \(\norm{D^2F(x)}\le45/|x|^4\), by summing absolute partial derivatives in each component. The argument \(a-b\) contributes factors two and four, respectively. The mixed mass terms contribute the second term in~\eqref{eq:hessian}. Every step passes \((36+d_0)\ell^2<d_0^3\).

For the state, Gronwall's inequality gives an amplification factor below three. For the variations, first add \(K_2\) times the state error times the largest column norm, below \(2^{13}\) including the velocity part, and then apply the same inequality. Using \(K_2<2^{19}\) and the checked reciprocal-time residual below \(2^{-494}\) gives the following local errors in scaled coordinates, including conversion at the endpoint,
\begin{equation}\label{eq:local}
 e_j=2^{-329}\ell_j^2/r_{0,j}^2+2^{-380},\qquad e_A=2^{-270}
 \quad\text{per derivative column}.
\end{equation}
Supplement~S1, \path{proof/PROOF.md}, gives the operation counts and range estimates for these bounds.

\subsection{Propagation in moving coordinates}\label{app:frame}
Use the augmented frame \(\Bcal_j\) and the scaling \(W_j\) given by
\[
 \Bcal_j=\begin{pmatrix} B_j&z_j\\0&1\end{pmatrix},\qquad
 W_j=\operatorname{diag}(I_4,\ell_j I_4,1),\qquad \Bcal_0=I_9.
\]
The last column carries the derivative with respect to mass at fixed initial state. If \(\widehat A_j\) is the computed scaled augmented derivative, round the entries of
\(W_j^{-1}\widehat A_j W_j\Bcal_j\) down to multiples of \(\epsilon\) to obtain \(\Bcal_{j+1}\). The last row is exact. Set \(U_j=\norm{W_j\Bcal_j}\) and bound
\(\norm{B_{j+1}^{-1}\operatorname{diag}(I_4,\ell_j^{-1} I_4)}\) by \(C_j\). To do this, check a proposed inverse \(P_j\) by \(\norm{I-P_j B_{j+1}}<1/30\) and use twice the scaled norm of \(P_j\). Only the state block is needed since the last row of every error is zero.

In frame coordinates the constant error, derivative error and Hessian of a step are bounded by
\[
 E_j=C_j e_j,\qquad b_j=10 C_j U_j e_A,\qquad
 L_j=9 C_j K_{2,j}U_j^2 .
\]
The factor ten includes nine columns and the rounding of the frame. For the last bound the second variation on the unit interval costs at most
\(K_{2,j}\int_0^1\exp(1-s)\exp(2s)\,ds<9K_{2,j}\).
Write \(\mathcal E=\sum E_j\), \(\mathfrak b=\sum b_j\) and \(\mathcal L=\sum L_j\). Outward rounding gives
\[
 \mathcal E<1.946\times10^{-92},\qquad
 \mathfrak b<6.546\times10^{-63},\qquad
 \mathcal L<2.033\times10^{27}.
\]

The initial radius in augmented coordinates is bounded by
\(r_{\rm in}=4\epsilon+4\rho+3\mu\) from \(Y(p,m)\). Put \(a_0=2(r_{\rm in}+\mathcal E)\).
The tests
\begin{align*}
 r_{\rm in}+\mathcal E+\mathfrak b a_0+\tfrac12\mathcal L a_0^2&<a_0,\\
 2a_0\max_j\norm{\Bcal_j}&<2^{-90},\qquad
 3a_0\max_j U_j<2^{-65}
\end{align*}
close the induction. Indeed, while the frame radius is bounded by \(a_0\), the physical input satisfies the hypothesis of~\eqref{eq:clearance}, and Taylor's formula adds at most \(E_j+b_j a_0+L_j a_0^2/2\) to the radius. At the centre use \(r_{\rm in}=4\epsilon\) separately.

For the derivative the normalized step deviations from the identity sum in norm to at most \(\beta=\mathfrak b+\mathcal L a_0<1/4\). The product of the normalized derivatives differs from the identity by at most \(\exp(\beta)-1\le2\beta\). Let \(\Bcal_f\) be the last frame, with state block \(B_f\). The time from \(t_f\) to \(T/2\) has absolute value at most \(\rho\), or \(\epsilon\) at the centre. Within \(1/100\) of the terminal anchor the pair distances exceed \(3/4\), the field norm is below 32 and its augmented derivative norm is below 512. Thus the extra flow remains in that neighbourhood and its derivative differs from the identity by at most \(1024\rho\). Including this time band yields
\begin{equation}\label{eq:sigma}
 A=B_f(I+\Delta_A),\qquad
 \norm{\Delta_A}\le \sigma=2\beta+1024\rho\,\norm{B_f^{-1}}\norm{\Bcal_f}(1+2\beta).
\end{equation}
The same normalized estimate covers the mass column. The shooting derivative uses the physical initial-mass correction in Appendix~\ref{app:mass}.

\begin{table}[htbp]
\centering\small
\caption{Outward upper bounds in~\eqref{eq:eta} and~\eqref{eq:sigma}. All boxes have the same centre \(\bar p\). The last box is used only for uniqueness.}\label{tab:proof}
\begin{tabular}{@{}ccrrr@{}}\toprule
\(\rho\)&\(\mu\)&\(\theta\)&\(\eta\)&\(\sigma\)\\\midrule
\(10^{-72}\)&0&\(9.485\times10^{-38}\)&\(1.396\times10^{-14}\)&\(3.253\times10^{-44}\)\\
\(10^{-65}\)&\(10^{-68}\)&\(9.492\times10^{-31}\)&\(0.035282\)&\(3.255\times10^{-37}\)\\
\(2\times10^{-40}\)&0&\(1.897\times10^{-5}\)&\(1.897\times10^{-5}\)&\(6.505\times10^{-12}\)\\
\bottomrule\end{tabular}
\end{table}

\subsection{Resolving the sign of the trace gap}\label{app:sign}
Put \(N_R=B_f^{-1}RB_f\), \(M_0=RN_R\) and \(u_0=2\norm{N_R}\sigma/(1-\sigma)\). By~\eqref{eq:monodromy} and~\eqref{eq:sigma},
\[
 M-M_0=R(I+\Delta_A)^{-1}(N_R\Delta_A-\Delta_A N_R),\qquad
 \norm{M-M_0}\le u_0 .
\]
After removing the linear term \(R(N_R\Delta_A-\Delta_A N_R)\), the remainder has norm at most \(\sigma u_0\). Denote the right-hand side of~\eqref{eq:trace} by \(\Fpm_x(M)\) and define
\[
 D_x=2[(\tr M_0-4-x)I-M_0],\qquad J_x=D_xRN_R-N_RD_xR .
\]
For \(\mathfrak d(L)=\sum_j\max_i |L_{ij}|\), one has \(|\tr(L\Delta_A)|\le\mathfrak d(L)\sigma\). Cyclic invariance of the trace in the linear term gives
\[
 |\Fpm_x(M)-\Fpm_x(M_0)|
 \le \mathfrak d(J_x)\sigma+\mathfrak d(D_x)\sigma u_0+112u_0^2 .
\]
Indeed the quadratic term is bounded by \((8^2+8)u_0^2\), so the last coefficient is conservative. Separating the linear term preserves cancellation in the sign test.

For \(\kappa=4-\tau>0\) and \(\delta=s_1-2\), the positive solution of
\(\delta^2+\kappa\delta+P(2)=0\) gives
\[
 \delta=\frac{-2P(2)}{\kappa+\sqrt{\kappa^2-4P(2)}},\qquad
 \lambda_+-1=\frac{\delta+\sqrt{\delta(4+\delta)}}2 .
\]
We bound the trace error by \(8u_0\) and take outward integer square roots. Table~\ref{tab:spectral} gives the resulting intervals.

\begin{table}[htbp]
\centering\small
\caption{Enclosures at the equal-mass root. The scale factors in the first column apply to both endpoints.}\label{tab:spectral}
\begin{tabular}{@{}lrr@{}}\toprule
Quantity & Lower bound & Upper bound\\\midrule
\(10^{25}\cdot 2P(2)\)&\(-3.779506280417917\)&\(-3.779506280417905\)\\
\(2P(-2)\)&\(0.06886569506090507\)&\(0.06886569506090508\)\\
\(10^{26}(s_1-2)\)&\(4.734571900044644\)&\(4.734571900044658\)\\
\(s_2\)&\(-1.991391788117387\)&\(-1.991391788117386\)\\
\(10^{13}(\lambda_+-1)\)&\(2.175907144168995\)&\(2.175907144168999\)\\
\(\mathcal T_*\)&\(455.5074142934647\)&\(455.5074142934648\)\\
\(10^4d_{\min}\)&\(1.01312969\)&\(1.01706745\)\\
\bottomrule\end{tabular}
\end{table}
\FloatBarrier
\clearpage
\section{Verification along the mass branch}\label{app:mass}

\subsection{The mass column and the derivative of the root}
At fixed initial state \(y=Y(p,m)\), the column \(\chi(t)=\partial_m\phi_t^m(y)\) solves
\[
 \dot \chi=D_y f_m(\phi_t^m(y))\chi+(0,0,-F(a),-F(b)),\qquad \chi(0)=0 ,
\]
where each zero represents a planar vector. At fixed \(p\) the shooting derivative therefore uses
\[
 H_m=Dg(Z)\left[\chi(T/2)+A\,(0,0,-2u/m^2,-2u/m^2)^{\mathsf T}\right].
\]
The last term accounts for the dependence of the initial velocities on \(m\). The mass interval uses the second row of Table~\ref{tab:proof} for both the contraction and derivative transport. Table~\ref{tab:massbranch} follows by applying Appendix~\ref{app:sign} with that value of \(\sigma\).

\begin{table}[htbp]
\centering\small
\caption{Uniform bounds for \(|m-1|\le10^{-68}\). The distance bound of Table~\ref{tab:spectral} also holds throughout this interval.}\label{tab:massbranch}
\begin{tabular}{@{}lrr@{}}\toprule
Quantity & Lower bound & Upper bound\\\midrule
\(10^{25}\cdot 2P(2)\)&\(-3.77950634\)&\(-3.77950622\)\\
\(2P(-2)\)&\(0.06886569506090507\)&\(0.06886569506090508\)\\
\(10^{13}(\lambda_+(m)-1)\)&\(2.17590712\)&\(2.17590716\)\\
\bottomrule\end{tabular}
\end{table}

Differentiate \(H(p(m),m)=0\) and precondition by \(C\). Since \(\norm{I-CH_p}\le\theta<1\),
\[
 \norm{p'(m)+CH_m}\le\frac{\theta}{1-\theta}\norm{CH_m}.
\]
Using \(p'=(u_x',u_y',T')\) in~\eqref{eq:energy} gives
\begin{align*}
 E'&=2(1+2/m)u\cdot u'-2|u|^2/m^2-2,\\
 \mathcal T'&=\sqrt{-E}\big[(-E)T'-\tfrac32 E'T\big].
\end{align*}
These formulas yield the variational bounds in Table~\ref{tab:massslope}.

\subsection{Quadrature of the action}
At \(m=1\) the integrand in~\eqref{eq:massaction} is
\[
 \frac{|\dot a+\dot b|^2}{18}+\frac1{|a|}+\frac1{|b|}.
\]
Reversal doubles its half-period integral. On each step we square the differentiated position sum after conversion to physical time and approximate each reciprocal distance by \(S V_3\) from Appendix~\ref{app:local}. We integrate the coefficients through degree 55. The weighted norm of each velocity-sum component is below \(124/\ell\le2^{43}\). Each product \(SV_3\) has weighted norm below \(2^{25}\). Hence the omitted integral in unit time is bounded by \(2^{84}8^{-56}=2^{-84}\). Including the rounding and local state errors costs less than \(2^{-70}\) per step.

For the equal-mass box the sharper bound \(3a_0\max_j U_j<2^{-119}\) controls the deviation from the reference flow in scaled coordinates. The physical velocity error is below \(2^{-83}\) per component. Combined with \(d_{\min}>10^{-4}\) and the terminal time band, the resulting half-integral error is less than \(10^{-13}\). The action calculation and the variational calculation share the reference trajectory but evaluate different expressions for the slope.

\begin{table}[htbp]
\centering\small
\caption{Strict bounds on the physical period derivative and on the derivative of \(W=\mathcal T/184\). The last row holds throughout \(I_m\), including \(m=1\).}\label{tab:massslope}
\begin{tabular}{@{}lll@{}}\toprule
Quantity & Method & Enclosure\\\midrule
\(T'(1)\)&Variational&\((35.28171221245323,\,35.28171221245324)\)\\
\(W'(1)\)&Action&\((2.6941300128694500,\,2.6941300128694515)\)\\
\(W'(m)\)&Variational&\((2.69413001286945077787,\,2.69413001286945077788)\)\\
\bottomrule\end{tabular}
\end{table}

\FloatBarrier
\subsection{Variation of the action integral}
We can also bound the change in the normalized slope on \(I_m\). Compare the orbits at \(m\) and \(1\) on the common reference mesh. By Appendix~\ref{app:frame}, the componentwise differences in \(q,\dot q\) are at most \(e_q=6a_0\max_j U_j\) and \(e_v=2^{36}e_q\), respectively. Negative energy and \(d_{\min}>10^{-4}\) imply \(K<3.1\times10^4\), so each absolute speed is below 300. Since \(\dot r_3=-(\dot a+\dot b)/(m+2)\), the third velocities differ in Euclidean norm by at most \(2e_v+300\mu\). The integrands in~\eqref{eq:massaction} therefore differ by at most
\[
 B_G=300(2e_v+300\mu)+4\times10^8 e_q .
\]
Each integrand is below \(10^5\), and \(t_f<100\). The two terminal time corrections have total length at most \(2\rho\) on the half-period. On the shooting box, \(1<-E<2\) and~\eqref{eq:energy} gives \(|\sqrt{-E(m)}-\sqrt{-E(1)}|\le100\rho\). Doubling the half-period estimates gives
\[
 |\mathcal T'(m)-\mathcal T'(1)|
 \le 2(100B_G+2\rho\,10^5)+100\rho\cdot200\cdot10^5
 <1.60\times10^{-43}.
\]

\section*{Data and computation}\label{sec:computation}
The ancillary directory \path{anc/} contains the code, inputs and numerical outputs. The instructions in \path{anc/README.md} distinguish verification of saved results from recomputation. The checks use Python with assertions enabled. Fresh integrations also require a C++17 compiler with unsigned 128-bit integers.

\paragraph{Supplement S1.}
The enclosures are in \mbox{\texttt{proof/data/certificate.json}}. The arithmetic estimates are in \mbox{\texttt{proof/PROOF.md}}. In \path{anc/S1/}, running \mbox{\texttt{python3 check.py -{}-full}} recomputes all local maps on the supplied mesh, propagates the errors and checks the stated bounds. This procedure replays a single dyadic implementation. The subdirectories \path{catalogues/} and \path{growth/} contain the word comparisons and finite-displacement experiments.

\paragraph{Supplement S2.}
In \path{anc/S2/}, running \texttt{python3 check.py data} recomputes the projection diagnostics from 19 stored endpoints and tangent maps. Running \texttt{python3 newton.py} checks the half-period Newton update and a twentieth full-period integration. The corresponding results are in \mbox{\texttt{data/summary.csv}} and \path{newton/pair.json}.

\section*{Declaration of generative AI use}
I used ChatGPT and Codex (OpenAI) to help find relevant papers, write the manuscript, implement the computer-assisted proof and run the numerical experiments. I reviewed the manuscript and the main results and take full responsibility for the work.

\section*{Acknowledgements}
Minjung Gim is supported by National Institute for Mathematical Sciences (NIMS) funded by the Korea government (MSIT) (No.~B26810000).

\clearpage
\setlength{\bibsep}{5pt plus .5pt}\renewcommand{\bibfont}{\normalsize\raggedright}
\bibliographystyle{abbrvnat}
\bibliography{references}

\begin{thebibliography}{14}
\providecommand{\natexlab}[1]{#1}
\providecommand{\url}[1]{\texttt{#1}}
\expandafter\ifx\csname urlstyle\endcsname\relax
  \providecommand{\doi}[1]{doi: #1}\else
  \providecommand{\doi}{doi: \begingroup \urlstyle{rm}\Url}\fi

\bibitem[Chen et~al.(2026)Chen, Chen, Liang, and Yuille]{Chen}
Y.~Chen, Y.~Chen, K.~Liang, and A.~Yuille.
\newblock Linear and {KAM} stability of spatial three-body orbits, and their
  continuation to unequal masses, 2026.
\newblock \href{https://arxiv.org/abs/2612.37210}{arXiv:2612.37210}.

\bibitem[Chenciner and Montgomery(2000)]{CM}
A.~Chenciner and R.~Montgomery.
\newblock A remarkable periodic solution of the three-body problem in the case
  of equal masses.
\newblock \emph{Ann. of Math.}, 152\penalty0 (3):\penalty0 881--901, 2000.
\newblock \doi{10.2307/2661357}.

\bibitem[Fairgrieve and Jepson(1991)]{FJ}
T.~F. Fairgrieve and A.~D. Jepson.
\newblock {O. K.} {Floquet} multipliers.
\newblock \emph{SIAM J. Numer. Anal.}, 28\penalty0 (5):\penalty0 1446--1462,
  1991.
\newblock \doi{10.1137/0728075}.

\bibitem[Hristov and Hristova(2024)]{HH}
I.~Hristov and R.~Hristova.
\newblock An efficient approach for searching three-body periodic orbits
  passing through {Eulerian} configuration.
\newblock \emph{Astron. Comput.}, 49:\penalty0 100880, 2024.
\newblock \doi{10.1016/j.ascom.2024.100880}.

\bibitem[Hristov et~al.(2026)Hristov, Hristova, and Tanikawa]{HHT}
I.~Hristov, R.~Hristova, and K.~Tanikawa.
\newblock An extensive search for stable periodic orbits of the equal-mass zero
  angular momentum three-body problem.
\newblock \emph{New Astron.}, 125:\penalty0 102528, 2026.
\newblock \doi{10.1016/j.newast.2026.102528}.

\bibitem[Kapela and Sim{\'o}(2007)]{KS}
T.~Kapela and C.~Sim{\'o}.
\newblock Computer assisted proofs for nonsymmetric planar choreographies and
  for stability of the {Eight}.
\newblock \emph{Nonlinearity}, 20\penalty0 (5):\penalty0 1241--1255, 2007.
\newblock \doi{10.1088/0951-7715/20/5/010}.

\bibitem[Li and Liao(2017)]{LL}
X.~Li and S.~Liao.
\newblock More than six hundred new families of {Newtonian} periodic planar
  collisionless three-body orbits.
\newblock \emph{Sci. China Phys. Mech. Astron.}, 60\penalty0 (12):\penalty0
  129511, 2017.
\newblock \doi{10.1007/s11433-017-9078-5}.

\bibitem[Li et~al.(2018)Li, Jing, and Liao]{LJL}
X.~Li, Y.~Jing, and S.~Liao.
\newblock Over a thousand new periodic orbits of a planar three-body system
  with unequal masses.
\newblock \emph{Publ. Astron. Soc. Japan}, 70\penalty0 (4):\penalty0 64, 2018.
\newblock \doi{10.1093/pasj/psy057}.

\bibitem[Montgomery(2015)]{Montgomery}
R.~Montgomery.
\newblock The three-body problem and the shape sphere.
\newblock \emph{Amer. Math. Monthly}, 122\penalty0 (4):\penalty0 299--321,
  2015.
\newblock \doi{10.4169/amer.math.monthly.122.04.299}.

\bibitem[Roberts(2007)]{Roberts}
G.~E. Roberts.
\newblock Linear stability analysis of the figure-eight orbit in the three-body
  problem.
\newblock \emph{Ergodic Theory Dynam. Systems}, 27\penalty0 (6):\penalty0
  1947--1963, 2007.
\newblock \doi{10.1017/S0143385707000284}.

\bibitem[Semay(2018)]{Semay}
C.~Semay.
\newblock Three theorems of quantum mechanics and their classical counterparts.
\newblock \emph{Eur. J. Phys.}, 39\penalty0 (5):\penalty0 055401, 2018.
\newblock \doi{10.1088/1361-6404/aac74c}.

\bibitem[Sun(2018)]{Sun}
B.~H. Sun.
\newblock {Kepler}'s third law of {$n$}-body periodic orbits in a {Newtonian}
  gravitation field.
\newblock \emph{Sci. China Phys. Mech. Astron.}, 61\penalty0 (5):\penalty0
  054721, 2018.
\newblock \doi{10.1007/s11433-017-9154-0}.

\bibitem[Sun(2026)]{Sun26}
B.~H. Sun.
\newblock {Kepler}'s third law for {$N$}-body periodic orbits: Exact and
  approximate forms, 2026.
\newblock Preprints.org, version 1, 24 September 2026.
  \doi{10.20944/preprints202609.2109.v1}.

\bibitem[{\v{S}}uvakov and Dmitra{\v{s}}inovi{\'c}(2013)]{SD}
M.~{\v{S}}uvakov and V.~Dmitra{\v{s}}inovi{\'c}.
\newblock Three classes of {Newtonian} three-body planar periodic orbits.
\newblock \emph{Phys. Rev. Lett.}, 110\penalty0 (11):\penalty0 114301, 2013.
\newblock \doi{10.1103/PhysRevLett.110.114301}.

\end{thebibliography}
\end{document}